\documentclass[reqno]{amsart}

\pdfoutput=1

\usepackage{amsmath}
\usepackage{amsfonts}
\usepackage{amssymb}
\usepackage{enumerate}
\usepackage{amstext}
\usepackage{amsbsy}
\usepackage{amsopn}
\usepackage{amsthm}
\usepackage{mathtools}
\usepackage{mathrsfs}
\usepackage{amsxtra}
\usepackage{upref}
\usepackage[pdftex]{color}
\usepackage[expansion=false]{microtype}
\usepackage{tikz}
\usepackage{float}
\usepackage[hidelinks]{hyperref}
\usepackage[english]{babel}

\hypersetup{
  pdftitle={Exponential mixing for the measure of maximal entropy of finite horizon Sinai billiards},
  pdfauthor={Yuri Lima and Carlos Matheus}
}

\newtheorem{theorem}{Theorem}

\newtheorem{ltheorem}{Theorem}

\newtheorem{lemma}[theorem]{Lemma}
\newtheorem{proposition}[theorem]{Proposition}

\theoremstyle{definition}

\theoremstyle{remark}

\newtheorem*{remark*}{\bf Remark}

\numberwithin{equation}{section}
\numberwithin{theorem}{section}
\newcommand{\norm}[1]{{\left\| #1 \right\|}}

\newcommand{\ve}{\varepsilon}

\newcommand{\wh}{\widehat}

\newcommand{\vf}{\varphi}

\newcommand{\R}{\mathbb{R}}

\newcommand{\Z}{\mathbb{Z}}

\newcommand{\htop}{h_{\rm top}}

\newcommand{\T}{\mathbb T}
\newcommand{\LL}{\mathscr{L}}
\newcommand{\FF}{\mathscr{F}}
\newcommand{\SSing}{\mathcal S}
\newcommand{\PP}{\mathbb P}
\newcommand{\ind}{\mathbf 1}
\newcommand{\mum}{\mu_{\rm max}}
\newcommand{\Law}{\operatorname{Law}}
\newcommand{\Cov}{\operatorname{Cov}}
\newcommand{\TV}{\mathrm{TV}}
\newcommand{\dd}{\,\mathrm d}
\newcommand{\cl}[1]{\overline{#1}}
\definecolor{unstable}{RGB}{24,75,111}
\definecolor{stable}{RGB}{158,70,28}
\definecolor{axisink}{RGB}{36,53,70}
\definecolor{overlap}{RGB}{95,62,142}
\tikzset{
  inner domain/.style={fill=#1!32.25},
  inner edge/.style={draw=#1,line width=.6pt},
  domain tip/.style={fill=#1,draw=white,line width=.5pt},
  overlap edge/.style={draw=overlap,dash pattern=on 2.3pt off 1.6pt,line width=.65pt}
}
\newcommand{\boundaryD}{(-1,0)--(-.5,.6)--(0,1)--(1,0)
  --(0,-1)--(-.5,-.6)--cycle}
\newcommand{\drawdomains}{%
  \foreach \side/\ink in {1/unstable,-1/stable}{
    \begin{scope}[yscale=\side]
      \filldraw[fill=\ink!10,draw=\ink,line width=.5pt]
        (-2.2,-1.66)--(-1.65,-.78)--(-.5,.6)--(.35,1.28)
        --(2.2,1.66)--(1.65,.65)--(-.35,-1.35)--cycle;
    \end{scope}
  }
  \filldraw[fill=overlap!11,draw=overlap!11,line width=.65pt] \boundaryD;
}

\newif\ifshowchanges
\showchangestrue
\definecolor{revisionink}{RGB}{145,13,91}
\newcommand{\revisioncolor}{\ifshowchanges\color{revisionink}\fi}

\begin{document}

\title[Exponential mixing for Sinai billiards]
{Exponential mixing for the measure of maximal\\
entropy of finite horizon Sinai billiards}

\author{Yuri Lima}
\address{Instituto de Matemática e Estatística, Universidade de São Paulo,
Rua do Matão, 1010, 05508-090 São Paulo, SP, Brazil}
\email{yurilima@gmail.com}

\author{Carlos Matheus}
\address{CMLS, CNRS, École polytechnique, Institut Polytechnique de Paris,
91128 Palaiseau Cedex, France}
\email{carlos.matheus@math.cnrs.fr}

\date{\today}

\begin{abstract}
This article shows exponential decay of correlations for H\"older observables with respect to the measure of maximal 
entropy of every finite horizon Sinai billiard map. 
The proof uses a symbolic criterion for $\beta$-mixing of
the measure of maximal entropy of a subshift on 
a finite alphabet, which is of independent interest.
\end{abstract}

\maketitle

% ------------------------------------------------------------------

\section{Introduction}

Let $T:M\to M$ be the collision map of a finite horizon Sinai
billiard. Recently, Climenhaga and Day proved that
$T$ has a unique measure of maximal entropy (MME) $\mum$.
This article establishes exponential mixing for $\mum$.

\begin{ltheorem}\label{thm:billiard}
The unique measure of maximal entropy $\mum$ of a finite horizon Sinai billiard map is exponentially mixing: for every
$\alpha\in (0,1]$ there are $C_\alpha,c_\alpha>0$
such that for all $f,g\in C^\alpha(M)$ it holds
$$
 \left|\int f\,(g\circ T^n)\dd\mum
      -\int f\dd\mum\int g\dd\mum\right|
 \leq C_\alpha e^{-c_\alpha n}\norm{f}_{C^\alpha}\norm{g}_{C^\alpha},
 \ \ \forall n\geq 1.
$$
\end{ltheorem}

Billiards are classical examples in dynamics. Since the work of
Sina{\u\i} \cite{Sinai}, they serve as a prototypical example
to develop new methods, later used in wider
contexts. This occurred for example with Pesin theory \cite{KS}
and the notion of standard pairs \cite{ChD}.

An important accomplishment was obtained by Young,
who proved exponential decay of
correlations for finite horizon Sinai billiard maps with respect to
the invariant volume \cite{Young}, using a technique nowadays
called {\em Young towers}.

The study of MMEs for billiards is more recent. 
We asked if a billiard map with positive topological entropy
admits an MME and, when it does, whether it is adapted and Bernoulli
\cite{LM}.
For finite horizon Sinai billiards, much is already known.
Baladi and Demers proved that, under a sparse recurrence
condition, there is a unique MME and
it is adapted and Bernoulli \cite{BD}, and this was 
later extended by Carrand without assuming the sparse recurrence
condition \cite{Car}. Using homoclinic classes, Lima,
Obata and Poletti proved that there is at
most one adapted MME \cite{LOP}. Finally,
Climenhaga and Day
proved recently the uniqueness of the MME \cite{CD},
call it $\mum$.

We address the mixing rates of $\mum$. 
Using Young towers, Demers and
Korepanov obtained a polynomial upper
bound for correlations of H\"older observables, under the 
sparse recurrence condition \cite{DK}.
Theorem~\ref{thm:billiard} establishes exponential mixing without any sparse recurrence assumption,
thus answering in the affirmative Problem~8.1 in the survey of
Demers and Liverani \cite{DL}. 

Theorem~\ref{thm:billiard} is deduced from a general result on
subshifts, Theorem~\ref{thm:symbolic} below. As we shall see in Section~\ref{sec:language}, this deduction requires two main ingredients:
\begin{enumerate}[$\circ$]
\item The work of Climenhaga and Day
\cite{CD}, who obtained precise
estimates on the number of admissible words in the symbolic coding.
\item An estimate on the number of minimally forbidden words,
a notion we define below.
\end{enumerate}

Let us now give the precise statement of Theorem~\ref{thm:symbolic}. For that, let $\Sigma\subset A^\Z$ be a subshift over a finite alphabet
$A$, with left shift $\sigma$ and entropy $h=\htop(\Sigma)>0$. Let
$\LL_n=\{x_{[0,n)}:x\in\Sigma\}$ denote the words of length $n$ of $\Sigma$, and $[w]=\{x\in\Sigma:x_{[0,n)}=w\}$ the cylinder of
$w\in\LL_n$.

\medskip
\noindent
{\sc Minimally forbidden word:}
A finite word is \emph{minimally forbidden} if it does not
occur in $\Sigma$ but every proper subword\footnote{Here, subwords are those defined by contiguos positions.} does. 
Let $\FF_n$ be the set of such words of length $n$.

\medskip
We now define exponential $\beta$-mixing. 
Let $\mu$ be a $\sigma$-invariant probability measure on $\Sigma$.
For a random sequence
$X=(X_j)_{j\in\Z}$ with law $\mu$ and $n\geq1$,
let\footnote{The total variation
of two probability measures $\mu_1,\mu_2$
is $\norm{\mu_1-\mu_2}_{\TV}=\sup_B|\mu_1(B)-\mu_2(B)|$,
where the supremum is taken over Borel sets.}
$$
\beta_\mu(n)=
\norm{\Law(X_{\leq0},X_{\geq n})-
       \Law(X_{\leq0})\otimes\Law(X_{\geq n})}_{\TV},
$$
where $X_{\leq0}=(X_j)_{j\leq0}$, $X_{\geq n}=(X_j)_{j\geq n}$.

\medskip
\noindent
{\sc Exponential $\beta$-mixing:} $\mu$ is called {\em exponentially $\beta$-mixing} if there are $C,c>0$ such that $\beta_\mu(n)\leq Ce^{-cn}$ for all $n\geq1$.

\medskip

The following theorem is a combinatorial criterion for 
exponential $\beta$-mixing for subshifts.

\begin{ltheorem}\label{thm:symbolic}
Let $\Sigma\subset A^\Z$ be a shift of positive entropy with a unique MME $\mu$. Assume that $\mu$ is totally ergodic and there are constants
$C_1,D,\eta>0$ such that for every $n\geq1$ the following bounds hold.
\begin{enumerate}[i.]
\item[{\rm (i)}] {\sc Language bound:}
\begin{equation}\label{eq:counts}
 e^{nh}\leq\#\LL_n\leq C_1e^{nh}.
\end{equation}
\item[{\rm (ii)}] {\sc Complexity gap:}
\begin{equation}\label{eq:forbidden}
 \#\FF_n\leq De^{(h-\eta)n}.
\end{equation}
\end{enumerate}
Then $\mu$ is exponentially $\beta$-mixing.
\end{ltheorem}

Theorem~\ref{thm:symbolic} is proved using a \emph{coupling}.
Given two independent sequences with law $\mu$, we look for
a position in $[0,n)$ at which the two sequences agree and
we can exchange their futures without creating any minimally
forbidden word. We run an algorithm to choose such a
position so that the resulting transformation preserves
$\mu\times\mu$. The main difficulty is to show that the
probability of failure is exponentially small in $n$.
For this, we fix $m$ sufficiently large and control the
appearance of minimally forbidden words at two scales.

\medskip
\noindent
{\sc Small scale.}
Consider the grid of positions $m\Z\cap[0,n)$.
We call a position {\em good} if the two sequences agree at this
position and exchanging their futures there does not create
any minimally forbidden word of length at most $m$.
Using an argument inspired by Misiurewicz's proof of the
variational principle \cite{Mis76}, we show that, except
for a set of exponentially small probability in $n$, a
positive proportion of the positions in the grid 
are good (Lemma \ref{lem:frequency}).
This proportion is independent of $m$.

\medskip
\noindent
{\sc Large scale.}
A good position may still fail to couple because of a
minimally forbidden word of length greater than $m$.
Given finitely many pairwise disjoint intervals of lengths
greater than $m$, we show that the probability that each
interval contains a position at which exchanging the futures
creates a minimally forbidden word occupying the entire
interval is exponentially small in the sum of their 
lengths (Lemma \ref{lem:disjoint}).
Although no independence between these events is assumed,
the language bound and the complexity gap allow us to obtain
this estimate by a combinatorial counting argument.

\medskip
The connection between the two scales is that, if the
coupling algorithm fails, then every good position is
covered by an interval of occurrence of a minimally
forbidden word of length greater than $m$. A covering
argument allows us to extract a family of pairwise disjoint
such intervals whose total length is bounded from below
by a positive multiple of $n$, provided that a positive
proportion of the positions are good. The large scale
estimate then gives the desired exponential bound.

Finally, once we dispose of Theorem~\ref{thm:symbolic} in our toolkit, we observe that, for the billiard subshift of Section~\ref{sec:language}, the results of \cite{CD} give all the hypotheses of
Theorem~\ref{thm:symbolic} except \eqref{eq:forbidden}. To prove
it (and, \emph{a fortiori}, complete the proof of Theorem~\ref{thm:billiard}), to each minimally forbidden word we associate two
``cells'' in the phase space $M$, each determined by roughly half the word and whose boundaries are singularity curves, such that the ``tip'' of one of these cells lies in the closure of the other (Lemma \ref{lem:tips}). Using the
linear complexity bound for singularity curves proved by Bunimovich, Sinai and Chernov \cite[Lemma~8.4]{BSC}, this implies that the other half
of the minimally forbidden word has $O(n)$ possibilities. 
This gives the bound $\#\FF_n\leq Cn e^{nh/2}$. 

\subsection{Strong positive recurrence}

Theorem~\ref{thm:billiard} {\em cannot} in general be proved from
strong positive recurrence (SPR) of the Markov coding $\wh\pi$
of \cite{ALP}. Let $d(x)$ be the distance
to the singular set $\SSing_{-1}\cup\SSing_1$
(see Section~\ref{sec:language}).
If an irreducible component of entropy $h=\htop(T)$ were SPR,
its MME $\wh\mu$ would project to $\mum$. Under $\wh\mu$, the first entrance time $\tau$
into any nonempty finite union of one-symbol cylinders in this
component would have exponential tails
\cite[Corollary~7.8]{BCS}. Using that on the non-uniformly recurrent set 
${\rm NUH}^\#$ the size $q(x)$ of the Pesin chart at $x$:
\begin{enumerate}[$\circ$]
\item varies slowly, i.e. $e^{-\ve}\leq \tfrac{q\circ T}{q}\leq e^\ve$;
\item is uniformly bounded away from zero on each one-symbol cylinder;
\item $q(x)\leq C d(x)^\gamma$ for some $C,\gamma>0$ \cite{ALP},
\end{enumerate}
it follows that $d(\wh\pi\omega)\geq ce^{-a\tau(\omega)}$ for some $a,c>0$,
thus $\int d(x)^{-\theta}\dd\mum(x)<\infty$ for some $\theta>0$.

\begin{ltheorem}\label{thm:spr}
Suppose a finite horizon Sinai billiard has an orbit of period
four with a single grazing collision $x_0$, as in
\cite[Figure~1(a)]{CDLZ}. Then $\int d(x)^{-\theta}\dd\mum(x)=\infty$
for every $\theta>0$. In particular, no irreducible component of entropy
$h$ in this coding is SPR.
\end{ltheorem}

\begin{proof}[Sketch of proof]
Write $F=T^4$. We use two facts.
\begin{enumerate}[{\rm (1)}]
\item The one-sided local manifolds $W^s,W^u$ of $x_0$ bound a
sector free of singularities of $F$ and $F^{-1}$. On $W^s$ and
$W^u$, respectively, $F$ and $F^{-1}$ contract distances to $x_0$
quadratically \cite[Section~3]{CDLZ}.
\item A forward iterate of a subarc of $W^u$ crosses a Cantor
rectangle of positive $\mum$-measure
\cite[Propositions~3.19 and~3.22]{CD}.
Pulling back its stable leaves gives stable arcs crossing $W^u$
whose futures have positive $m^+$-measure. Similarly, we obtain
unstable arcs crossing $W^s$ whose pasts have positive
$m^-$-measure, where $m^\pm$ are the one-sided measures of \cite{CD}.
\end{enumerate}
In each family take a subset of positive measure whose arcs
extend a fixed distance into the sector. There the stable arcs
expand under $F^{-n}$ and the unstable ones under $F^n$ without
being cut.
By (1) and transversality, every pair intersects around a neighborhood of radius
$r_n=e^{-b2^n}$ of $x_0$ for some $b>0$ and all large $n$.
Extending the pasts and futures by $4n$ symbols multiplies each
one-sided measure by $e^{-4nh}$. Thus by the product formula
\cite[Sections~2.3--2.4]{CD}, for every $\theta>0$,
\[
 \int d(x)^{-\theta}\dd\mum(x)
 \geq r_n^{-\theta}\mum(B(x_0,r_n))
 \geq c'e^{b\theta 2^n-8nh}
\]
explodes to infinity.
\end{proof}

\subsection{AI disclosure}

We were surprised by the proof proposed by ChatGPT (OpenAI) in the course of our discussions on the mixing rates of measures of maximal entropy for dispersing billiards. Since the argument proves an important conjecture in the theory of billiards, and the abstract theorem underlying the proof might be of independent interest in other areas, such as complexity theory, information theory and probability, we decided to fully understand the arguments and provide our own presentation of them, taking into account similar ideas that had appeared in the literature and giving due credit to previous contributions. We also used ChatGPT in the preparation of this manuscript. We take full responsibility for its contents.

\subsection{Acknowledgements} 

The first author was supported by CNPq/Universal 401737/2025-0, Instituto Serrapilheira grant
“Jangada Dinâmica: Impulsionando Sistemas Dinâmicos na Região Nordeste”, and FAPESP grant
2025/11400-7.

\section{Exponential mixing for subshifts}\label{sec:symbolic}

Throughout this section we assume the hypotheses of
Theorem~\ref{thm:symbolic}. In particular,
$h=\htop(\Sigma)>0$ is the topological entropy of the restriction $\sigma:\Sigma\to\Sigma$.

For $x\in \Sigma$ and $I=\{a,a+1,\ldots,b\}\subset\Z$,
write $x_I=(x_a,x_{a+1},\ldots,x_b)$. For simplicity,
write
$x_{\leq i}=x_{(-\infty,i]}$, $x_{<i}=x_{(-\infty,i)}$ and
similarly $x_{\geq i},x_{>i}$.

\medskip
\noindent
{\sc Language and cylinders:}
Let $\LL_n=\{x_{[0,n)}:x\in\Sigma\}$ denote the words of length $n$ of $\Sigma$, and $\LL=\bigcup_{n\geq 1}\LL_n$ denote
the \emph{language} of $\Sigma$. For $w\in \LL_n$,
let $[w]=\{x\in\Sigma:x_{[0,n)}=w\}$ be the cylinder defined by $w$ at the zeroth position.

\medskip
We let $\LL_0=\{\emptyset\}$, so that $\#\LL_0=1$,
and write $|I|$ for
the number of integers in an interval $I\subset\Z$.
Every nonempty finite word outside $\LL$ contains
a minimally forbidden word, obtained by choosing a shortest
forbidden subword. The same holds for every sequence outside
$\Sigma$, since $\Sigma$ is closed and shift invariant.

The product space $\Sigma^2$, where couplings will be considered, is equipped with a product dynamics $S=\sigma\times\sigma$ preserving the product probability measure $\PP=\mu\times\mu$.

\begin{lemma}\label{lem:productmme}
For all $m\geq1$, $\PP$ is the unique MME for $S^m$.
\end{lemma}

\begin{proof}
By ergodic decomposition, it is enough to prove the statement
for ergodic MMEs.
Fix $m\geq1$ and let $R=S^m$, whose topological entropy
is $2hm$. Clearly, $\PP$ is an
MME for $R$.
The idea of the proof is to first show that $R$ has
finitely many ergodic MMEs and then use the fact that
$\sigma\times{\rm Id}$ commutes with $R$ to permute them.

\medskip
\noindent
{\sc Step 1:} $R$ has at most $C_1^2$ ergodic MMEs.

\medskip
Let $\nu_1,\ldots,\nu_k$ be distinct ergodic MMEs
for $R$, and consider the probability measure
$\nu=\frac{1}{k}\sum_{i=1}^k\nu_i$.
Let $\mathcal R=\{B_1,\ldots,B_k\}$ be the partition
of $\Sigma^2$ modulo $\nu$, where $B_i$ is the set of generic points for $\nu_i$.
In particular,
$\nu(B_i)=\frac{1}{k}$ and $\nu(\,\cdot\,|B_i)=\nu_i$.
Let $\mathcal Q$ be the partition of $\Sigma^2$ into
products of cylinders $[u]\times[v]$ where
$u,v\in\LL_m$, and let
$\mathcal Q_n=\bigvee_{j=-n}^{n}R^{-j}\mathcal Q$.
On one hand,
\begin{align*}
&\,H_\nu(\mathcal Q_n\vee\mathcal R)
=H_\nu(\mathcal R)+H_\nu(\mathcal Q_n|\mathcal R)
=\log k+\frac1k\sum_{i=1}^k H_{\nu_i}(\mathcal Q_n)\\
&\geq\log k+\frac1k\sum_{i=1}^k(2n+1)h_{\nu_i}(R,\mathcal Q)
=\log k+2hm(2n+1),
\end{align*}
where we used subadditivity of
entropy and the fact that $\mathcal Q$ is a generating
partition for $R$.
On the other hand, the language bound of
Theorem~\ref{thm:symbolic} gives
$\#\mathcal Q_n=(\#\LL_{m(2n+1)})^2
\leq C_1^2e^{2hm(2n+1)}$
and so
$$
H_\nu(\mathcal Q_n\vee\mathcal R)
 =H_\nu(\mathcal Q_n)+H_\nu(\mathcal R|\mathcal Q_n)
 \leq 2\log C_1+2hm(2n+1)+H_\nu(\mathcal R|\mathcal Q_n).
$$
By the upper and lower estimates, it follows
$\log k\leq 2\log C_1+H_\nu(\mathcal R|\mathcal Q_n)$.
Taking  $n\to+\infty$, we get $k\leq C_1^2$ as claimed.

\medskip
\noindent
{\sc Step 2:} Both marginals of every MME for $R$
are equal to $\mu$.

\medskip
First, we observe that $\mu$ is the unique MME for $\sigma^m$.
This is a standard argument: if $\rho$ is an MME for $\sigma^m$ then
$\frac1m\sum_{j=0}^{m-1}\sigma_*^j\rho$ is an MME for $\sigma$
and so it equals $\mu$. Ergodicity of $\mu$ for $\sigma^m$
thus gives $\rho=\mu$. Now, if $\nu$ is an MME for $R$, then
its marginals are MMEs for $\sigma^m$ and so equal $\mu$.

\medskip
\noindent
{\sc Step 3:} Every ergodic MME for $R$ equals $\PP$.\par\nobreak
\medskip\nobreak
Let $\nu$ be an ergodic MME for $R$ and consider $F=\sigma\times{\rm Id}$. This map is
invertible and commutes with $R$, hence it induces
a permutation among the finitely many ergodic MMEs for $R$, so there is
$q\geq1$ such that
$F_*^q\nu=\nu$.
In other words, $\nu$ is invariant under
$\sigma^q\times{\rm Id}$.
We claim that this implies $\nu=\PP$.
Indeed, for
$A,B\subset\Sigma$ measurable and $n\geq1$,
$$
\nu(A\times B)
=\frac{1}{n}\sum_{j=0}^{n-1}
\nu(\sigma^{-jq}A\times B)
=\int_{\Sigma^2}
\left(\frac{1}{n}\sum_{j=0}^{n-1}
\ind_A(\sigma^{jq}x)\right)\ind_B(y)\dd\nu(x,y).
$$
Since $\mu$ is totally ergodic, the above Birkhoff averages converge to $\mu(A)$ for $\mu$-a.e. $x\in\Sigma$ and hence, by Step 2,
for $\nu$-a.e. $(x,y)\in\Sigma^2$. By the
dominated convergence theorem and Step 2
again, $\nu(A\times B)=\mu(A)\mu(B)$.
Therefore $\nu=\PP$.
\end{proof}

We now approximate $\PP$ by means of finite words.
This is a classical idea in thermodynamic formalism,
see e.g. \cite{Bow75,Mis76}.
We follow the presentation of
\cite[Section~5.3]{CT}, applied to the product shift
$(\Sigma^2,S)$.

For each $N\geq1$ choose $x_w\in[w]$ arbitrarily for every $w\in\LL_N$ and consider
\[
 \lambda_N=\frac{1}{\#\LL_N}\sum_{w\in\LL_N}\delta_{x_w},
 \qquad \rho_N=\lambda_N\otimes\lambda_N,\qquad
 \PP_N=\frac1N\sum_{j=0}^{N-1}(S^j)_*\rho_N .
\]
The law of $\PP_N$ consists on selecting two words independently and uniformly among the chosen ones
and observe them at the same uniformly chosen position. Let $C_2=C_1^2$.

\begin{lemma}\label{lem:uniform}
The measures $\PP_N$ converge in the weak$^*$ topology to $\PP$ and 
\begin{equation}\label{eq:gibbs}
 \mu([w])\leq C_2 e^{-nh}\, ,
 \quad\text{for all }n\geq1\text{ and }w\in\LL_n.
\end{equation}
\end{lemma}

\begin{proof}
If $0\leq j\leq N-n$, there are at most
$\#\LL_j\,\#\LL_{N-j-n}$ ways to complete a prescribed word
$w\in\LL_n$ at position $j$ to a word of length $N$. By \eqref{eq:counts},
\begin{equation}\label{eq:uniformblock}
 \lambda_N(\sigma^{-j}[w])
 \leq \frac{\#\LL_j\,\#\LL_{N-j-n}}{\#\LL_N}
 \leq C_2 e^{-nh}.
\end{equation}
Thus, for $u,v\in\LL_n$ and $N\geq n$ we have
$$
\PP_N([u]\times[v])
=\frac1N\sum_{j=0}^{N-1}\lambda_N(\sigma^{-j}[u])\lambda_N(\sigma^{-j}[v])
\leq C_2^2e^{-2nh}+\frac{n-1}{N},
$$
where we used \eqref{eq:uniformblock} for $0\leq j\leq N-n$ and
bounded each of the remaining $n-1$ terms by one.

Let $\rho$ be a weak$^*$ accumulation point of $\PP_N$.
This measure is $S$-invariant. Also, since cylinders are clopen,
$\rho([u]\times[v])\leq C_2^2e^{-2nh}$ for all $n\geq1$ and $u,v\in\LL_n$.
Letting $\mathcal A=\{[u]\times[v]:u,v\in\LL_1\}$,
the above estimate gives that
$$
H_\rho\left(\bigvee_{j=0}^{n-1}S^{-j}\mathcal A\right)
\geq 2nh-2\log C_2.
$$
Dividing by $n$ and letting $n\to\infty$, we get that $\rho$ is an
MME for $S$ and so Lemma~\ref{lem:productmme} gives $\rho=\PP$.
This proves that $\PP_N$ converges weak$^*$ to $\PP$.

Finally, taking $u=v=w$ in the estimate for $\rho$, we get
$\mu([w])^2=\PP([w]\times[w])\leq C_2^2e^{-2nh}$,
which proves \eqref{eq:gibbs}.
\end{proof}

Next, we define the coupling. Intuitively, given two sequences, we cut them immediately after position $i$ 
and interchange the pieces. If the new sequences are admissible, 
the coupling is successful. More formally, let $i\in\Z$.

\medskip
\noindent
{\sc Bracket:} For $x,y\in\Sigma$,
the \emph{bracket} of $x,y$ at position $i$ is
$[x,y]_i=x_{\leq i}y_{>i}$.

\medskip
\noindent
{\sc Coupling:} The \emph{coupling} at position $i$ is the map $E_i:\Sigma^2\to(A^\Z)^2$ given by
$$
E_i(x,y)=\left([x,y]_i,[y,x]_i\right).
$$
The set where the coupling succeeds at position $i$ is
\[
 D_i=\left\{(x,y)\in\Sigma^2:x_i=y_i\text{ and } E_i(x,y)\in\Sigma^2\right\}.
\]

\medskip
Clearly, $E_i:D_i\to D_i$ is an involution. If $x_i=y_i$ and the coupling fails, one of the two brackets
contains a minimally forbidden word, and this word occurs on an
interval $[a,b]$ with $a\leq i<b$, since each side of the cut is
part of an admissible sequence. We first test the exchange using
only words of bounded length.

\medskip
\noindent
{\sc Good set $G_m$:} The \emph{good set} of size $m$ is the set $G_m$
of $(x,y)\in \Sigma^2$ such that $x_0=y_0$ and
neither $[x,y]_0$ nor $[y,x]_0$ contains a minimally
forbidden word of length at most $m$.

\medskip
Each $G_m$ is clopen and $D_0=\bigcap_{m\geq 1} G_m$.
We use the complexity gap \eqref{eq:forbidden}
to prove that the coupling succeeds with positive probability.

\begin{lemma}\label{lem:positive}
There is $p>0$ such that $\PP(D_i)=p$ for all $i\in\Z$.
\end{lemma}

\begin{proof}
Since $D_i=S^{-i}D_0$ and $\PP$ is $S$-invariant, it suffices to prove
that $\PP(D_0)>0$.
The idea is that two sequences that coincide on a long block can be
coupled with high probability at any position of this block. This is
direct for (step) subshifts of finite type, provided the block is sufficiently
long. In our setting, we use the complexity gap to control the probability
of failure of exchange.

For $k\geq1$, let $A_k=\{(x,y)\in\Sigma^2:x_{[0,k)}=y_{[0,k)}\}$.
By the Cauchy-Schwarz inequality and \eqref{eq:counts},
$$
 \PP(A_k)=\sum_{v\in\LL_k}\mu([v])^2
 \geq\frac{1}{\#\LL_k}\geq C_1^{-1}e^{-hk}.
$$
We claim that
\begin{equation}\label{eq:positivefinite}
 \PP(A_k\setminus D_0)\leq 2C_2^2De^{-hk}\sum_{\ell>k}\ell e^{-\eta\ell}.
\end{equation}
Indeed, let $(x,y)\in A_k\setminus D_0$ and assume that a minimally
forbidden word $w\in\FF_\ell$ occurs in $[x,y]_0$ on $[a,b]$.
Since $[x,y]_0$ agrees with $x$ up to position $k-1$ and with $y$
from position zero onwards, we have $a<0$ and $b\geq k$.
Write $w=uvz$, where $v=x_{[0,k)}=y_{[0,k)}$.
Then $x_{[a,k)}=uv$ and $y_{[0,b]}=vz$. Since the common block $v$
is counted twice, $|uv|+|vz|=\ell+k$. Hence, for fixed $w$ and $a$,
independence, $\sigma$-invariance of $\mu$ and \eqref{eq:gibbs} give
$$
 \PP\left[x_{[a,k)}=uv,\,y_{[0,b]}=vz\right]
 =\mu([uv])\mu([vz])\leq C_2^2e^{-h(\ell+k)}.
$$
For each $\ell>k$ there are at most $\ell$ choices for $a$.
Counting both brackets and using \eqref{eq:forbidden}, we obtain
\eqref{eq:positivefinite}. Hence, for $k$ large enough we conclude that
\[
 p:=\PP(D_0)\geq\PP(A_k)-\PP(A_k\setminus D_0)
 \geq\frac{1}{2C_1}e^{-hk}>0.\qedhere
\]
\end{proof}

Hence $\PP(G_m)\geq p$ for all $m$. Next, we prove that with high probability the
frequency of visits to $G_m$ along the progression $0,m,\ldots,(N-1)m$ is at least $p/2$.

\begin{lemma}\label{lem:frequency}
For each $m\geq1$ there are $C_m,c_m>0$ such that for all $N\geq1$,
\[
 \PP\left[\sum_{j=0}^{N-1}\ind_{G_m}\circ S^{jm}
                <\frac{pN}{2}\right]\leq C_m e^{-c_m N}.
\]
\end{lemma}

\begin{proof}
The proof is by contradiction.
If the estimate fails, then along some subsequence the probabilities of the exceptional 
sets decay at most subexponentially.
Normalize the measure on these sets and apply the argument
of Misiurewicz's proof of the variational principle
\cite{Mis76} to obtain an MME for $S^m$ which, by Lemma \ref{lem:productmme},
equals $\PP$.\footnote{A similar use of Misiurewicz's argument 
in this way appears in
Burguet's proof of Viana's conjecture for $C^\infty$
surface diffeomorphisms \cite{Burguet}, where he
constructs an SRB measure by considering empirical
averages of the normalized restrictions of Lebesgue
measure to sets of subexponentially small measure.}
But by construction $\PP[G_m]\leq p/2$,
a contradiction.

Now we proceed to the details. Let $R=S^m$, which has
entropy $2hm$.
Let $B_N$ be the exceptional subset where
$\sum_{j=0}^{N-1}\ind_{G_m}\circ R^{j}<\frac{pN}{2}$.
If the estimate fails, along some subsequence $\PP(B_N)=e^{-o(N)}$. Below,
we work along this subsequence. Consider the normalized measure $\nu_N=\PP(\,\cdot\,|B_N)$
and let $\mathcal Q=\{[u]\times[v]:u,v\in\LL_m\}$.
Write $\mathcal Q^q=\bigvee_{i=0}^{q-1}R^{-i}\mathcal Q$ for $q\geq1$.
Each atom $A$ of $\mathcal Q^N$ is a product of two cylinders of
length $mN$. By Lemma~\ref{lem:uniform},
\[
 \nu_N(A)=\frac{\PP(A\cap B_N)}{\PP(B_N)}
 \leq\frac{C_2^2 e^{-2hmN}}{\PP(B_N)}
 =e^{-2hmN+o(N)}
\]
and so
\begin{equation}\label{eq:partition}
 H_{\nu_N}(\mathcal Q^N)
 =-\sum_{A\in\mathcal Q^N}\nu_N(A)\log\nu_N(A)
 \geq 2hmN-o(N).
\end{equation}
Consider the averages $\overline{\nu}_N=\frac1N\sum_{j=0}^{N-1}R^j_*\nu_N$.
Passing to a subsequence, we may assume that $\overline{\nu}_N$ converges weak$^*$ to
a probability measure $\nu$, which is $R$-invariant.
We claim that $h_{\nu}(R)\geq 2hm$. Once this is proved,
since $R$ has topological entropy $2hm$, we obtain that
$\nu$ is an MME for $R$ and so
Lemma \ref{lem:productmme} implies that $\nu=\PP$.

Fix $q\geq1$ and $N\geq q$. For each $s\in\{0,\ldots,q-1\}$,
divide $[0,N)$ into disjoint blocks of length $q$ starting at
$s,s+q,\ldots$ and keeping only complete blocks. The two remaining
intervals have total length less than $2q$. By subadditivity,
\[
 H_{\nu_N}(\mathcal Q^N)
 \leq\sum_{\substack{0\leq j\leq N-q\\j\equiv s ({\rm mod}\, q)}}
 H_{R^j_*\nu_N}(\mathcal Q^q)+2q\log\#\mathcal Q.
\]
Summing over $s$ and using concavity of entropy, we get
$$
qH_{\nu_N}(\mathcal Q^N)
 \leq\sum_{j=0}^{N-1}H_{R^j_*\nu_N}(\mathcal Q^q)
       +2q^2\log\#\mathcal Q
 \leq N H_{\overline{\nu}_N}(\mathcal Q^q)+2q^2\log\#\mathcal Q.
$$
Dividing by $qN$ and using \eqref{eq:partition} gives
\[
 2hm-o(1)\leq\frac{1}{N}H_{\nu_N}(\mathcal Q^N)
 \leq\frac{1}{q}H_{\overline{\nu}_N}(\mathcal Q^q)
 +\frac{2q\log\#\mathcal Q}{N}\cdot
\]
The atoms of $\mathcal Q^q$ are clopen,
so taking $N\to\infty$ gives
$\tfrac{1}{q}H_{\nu}(\mathcal Q^q)\geq 2hm$.
Since $\mathcal Q$ is a generating partition for $R$, we conclude that
$h_{\nu}(R)=\inf_{q} \frac{1}{q}H_{\nu}(\mathcal Q^q)\geq 2hm$.

Finally, since $\nu_N(B_N)=1$, we have
\[
 p\leq\PP(G_m)=\nu(G_m)
 =\lim_{N\to\infty}\overline{\nu}_N(G_m)
 =\lim_{N\to\infty}\int_{B_N}
\Big( \frac1N\sum_{j=0}^{N-1}\ind_{G_m}\circ R^j\Big)\dd\nu_N
 \leq\frac p2\,,
\]
a contradiction.
\end{proof}

A coupling for an element in the good set can still fail because of a long minimally
forbidden word. We will estimate the probability of many
such obstructions on disjoint intervals.

\medskip
\noindent
{\sc Bad set $B_I$:} For an interval
$I=[a,b]\subset \Z$, let $B_I$ be the set of
$(x,y)\in\Sigma^2$
such that for some $i\in[a,b)$ at least one of the words
$x_{[a,i]}y_{[i+1,b]}$ and $y_{[a,i]}x_{[i+1,b]}$ is minimally forbidden.

\begin{lemma}\label{lem:disjoint}
There are $K_0,\delta>0$ and $m_0\geq1$ such that for every collection
of pairwise disjoint intervals $I_1,\ldots,I_k\subset\Z$ of lengths at least $m_0$, it holds
\[
 \PP\left[\bigcap_{i=1}^k B_{I_i}\right]
 \leq K_0\exp\left(-\delta\sum_{i=1}^k |I_i|\right).
\]
\end{lemma}

\begin{proof}
The idea to get this ``coarse independence estimate'' is that the language
bound and complexity gap allow to estimate the probability
of a minimally forbidden word of length $\ell$ to appear inside
an interval. Then a combinatorial argument allows to bootstrap
this estimate for many intervals at the same time.

We first count pairs of blocks on a single interval.
Fix an interval $I=[a,b]$ of length $\ell$. Assume
that $w=x_{[a,i]}y_{[i+1,b]}$ is minimally
forbidden for some $i$, and let $r=b-i$. 
\begin{enumerate}[$\circ$]
\item Choices for $i$: there are $<\ell$ choices.
\item Choices for $w$: there are $\leq De^{(h-\eta)\ell}$ choices.
\item Completion of $x_{[a,b]}$: the word $x_{[i+1,b]}$
has $\leq C_1e^{hr}$ choices.
\item Completion of $y_{[a,b]}$: the word $y_{[a,i]}$
has $\leq C_1e^{h(\ell-r)}$ choices.
\end{enumerate}
Multiplying, we obtain at most $C_2D\ell e^{(2h-\eta)\ell}$
possibilities, and similarly when
$y_{[a,i]}x_{[i+1,b]}$ is minimally forbidden.
This gives a bound of $2C_2D\ell e^{(2h-\eta)\ell}$ choices.

Now we consider $I_1,\ldots,I_k$ disjoint intervals
with $|I_i|=\ell_i$, ordered from left to right. Let $J$ be their convex hull, 
and $J_1,\ldots,J_{k-1}$ the intermediate intervals.
There are at most $C_2e^{2h|J_j|}$ choices
for the pair $(x_{J_j},y_{J_j})$. Multiplying all
together, the number of choices for $(x_J,y_J)$ is
bounded by
$$
\prod_{i=1}^k2C_2D\ell_i e^{(2h-\eta)\ell_i}
\prod_{j=1}^{k-1}C_2e^{2h|J_j|}
\leq \left[\prod_{i=1}^k 2C_2^2D\ell_i\right]
\exp\left[-\eta\sum_{i=1}^k\ell_i+2h|J|\right].
$$
By \eqref{eq:gibbs} and invariance, each such configuration
has measure at most
$C_2^2e^{-2h|J|}$ and so
$$
\PP\left[\bigcap_{i=1}^k B_{I_i}\right]\leq
C_2^2\left[\prod_{i=1}^k2C_2^2D\ell_i\right] \exp{\left[-\eta\sum_{i=1}^k \ell_i\right]}.
$$
Taking $m_0\geq 1$ large enough so that
$2C_2^2D\ell<\exp{(\tfrac{\eta}{2}\ell)}$ for all $\ell\geq m_0$, we get that
$$
\PP\left[\bigcap_{i=1}^k B_{I_i}\right]\leq
C_2^2\exp{\left[-\tfrac{\eta}{2}\sum_{i=1}^k \ell_i\right]}.
$$
Hence $K_0=C_2^2$ and $\delta=\tfrac{\eta}{2}$ satisfy
the claim.
\end{proof}

After a failed exchange, we use the first position at which a
forbidden word ends to decide where to try again.
This is the idea of the coupling algorithm that we now describe.
The resulting operation is a map $\Phi_n$ on $\Sigma^2$ that tries to couple two sequences for some $i\in [0,n)$.
Fix $m,n\geq1$. If $x_i=y_i$ and $(x,y)\notin D_i$, let $r_i$ be the least right endpoint of a minimally forbidden word appearing in $[x,y]_i$ or $[y,x]_i$.
Every such word crosses the cut, so $r_i>i$ and the minimum
exists. 
%For fixed $b$, the condition $r_i\leq b$ on this domain
%is a countable union of cylinder conditions. In particular $r_i$
%is measurable.

\medskip
\noindent
{\sc Algorithm for coupling:} Start with the marker at $i=0$. While $i<n$, use the following rules:
\begin{enumerate}[i.]
\item[{\rm (i)}] $x_i\ne y_i$: move the marker to $i+m$.
\item[{\rm (ii)}] $x_i=y_i$: we have two cases.
\begin{itemize}
\item[$\circ$]  $(x,y)\in D_i$: define $\Phi_n(x,y)=E_i(x,y)$ and stop.
\item[$\circ$] $(x,y)\notin D_i$: move the marker to $m\lceil \tfrac{r_i}{m}\rceil$.
\end{itemize}
\end{enumerate}
If the marker arrives at $i\geq n$, the coupling fails and we set $\Phi_n(x,y)=(x,y)$.

\medskip
The marker advances at least
$m$ positions at each unsuccessful attempt. The algorithm stops
after at most $\lceil n/m\rceil$ attempts and defines a measurable map.
Let $\mathscr{E}_n$ denote the set where the coupling fails.
In the sequel, we establish an exponential estimate for $\PP[\mathscr{E}_n]$.
We first consider the exchange at a fixed position.

\begin{lemma}\label{lem:fixed}
For every $i\in\Z$, the restriction $E_i:D_i\to D_i$ preserves $\PP|_{D_i}$.
\end{lemma}

\begin{proof}
Since $D_i=S^{-i}D_0$ and $E_i=S^{-i}\circ E_0\circ S^i$ on $D_i$,
it suffices by $S$-invariance of $\PP$ to consider $i=0$.

\medskip
\noindent
{\sc Step 1:} Measure preservation at the finite level.\par\nobreak

\medskip
For $0\leq j<N$, let
\[
A_{N,j}=\{(x,y)\in\Sigma^2: x_j=y_j\text{ and }x_{[0,j]}y_{[j+1,N)}, y_{[0,j]}x_{[j+1,N)}\in\LL_N\}.
\]
Since all pairs have the same $\rho_N$-probability $(\#\LL_N)^{-2}$, for every $f:(A^\Z)^2\to\R$
depending only on the coordinates in $[-r,r]$,
with $[j-r,j+r]\subset[0,N)$, we have
\begin{equation}\label{eq:finiteexchange}
 \int_{A_{N,j}} (f\circ S^j)\dd\rho_N
 =\int_{A_{N,j}} (f\circ E_0\circ S^j)\dd\rho_N.
\end{equation}
Indeed, under the above condition on $j$, the value of $f$
after the exchange is independent of the choice of representatives.

\medskip
\noindent
{\sc Step 2:} $E_0$ preserves $\PP|_{D_0}$.

\medskip
Since $E_0^2={\rm Id}$ on $D_0$ and the symbols at zero agree,
$E_0(D_0)=D_0$. It remains to prove $\PP$-invariance of $E_0:D_0\to D_0$.
Fix $m\geq1$. If $j\in [m,N-m)$, then
$A_{N,j}\subset S^{-j}G_m$, since every forbidden word of
length at most $m$ crossing the cut at $j$ would be contained
in $[0,N)$.
The idea is to prove that $S^{-j}G_m\setminus A_{N,j}$ has small $\rho_N$-measure
and then use \eqref{eq:finiteexchange}.
For a pair in this set, one of the two exchanged words contains a minimally forbidden
word of length $\ell>m$ crossing the cut (position $j$). For fixed $\ell$
there are at most $\ell-1$ possible starting positions. For
each of them and each word in $\FF_\ell$, the two
pieces on opposite sides of the cut come from independent words.
If their lengths are $s$ and $\ell-s$, then by
\eqref{eq:uniformblock} their joint probability is at most
$C_2^2e^{-hs}e^{-h(\ell-s)}=C_2^2e^{-h\ell}$. Counting both
exchanges and using \eqref{eq:forbidden}, we get
$$
 \rho_N(S^{-j}G_m\setminus A_{N,j})
 \leq 2C_2^2D\sum_{\ell>m}\ell e^{-\eta\ell}
 =:\ve_m
$$
where $\ve_m\to 0$ as $m\to\infty$.
Now take $f$ as in Step 1 and $m\geq r$. By
\eqref{eq:finiteexchange} and the latter estimate, for $N>2m$
\[
 \left|\int \ind_{G_m}(f-f\circ E_0)\dd\PP_N\right|=\left|\int_{G_m}(f-f\circ E_0)\dd\PP_N\right|
 \leq 2\norm{f}_\infty\left(\ve_m+\frac{2m}{N}\right),
\]
where the last term bounds the positions near the endpoints.
The first integrand is continuous, hence letting $N\to\infty$ and then $m\to\infty$ gives
\[
 \int_{D_0} f\dd\PP=\int_{D_0} (f\circ E_0)\dd\PP .
\]
Taking $f$ to be the indicator of any cylinder concludes the proof.
\end{proof}

We now show that the exchange made by the algorithm
preserves the joint distribution of the two sequences.

\begin{lemma}\label{lem:involution}
For all $m,n\geq1$, $\Phi_n$ is a measure-preserving involution of $(\Sigma^2,\PP)$.
\end{lemma}

\begin{proof}
For each $i\in m\Z\cap [0,n)$, let $A_i\subset\Sigma^2$
be the set where the algorithm stops with a successful
exchange at $i$. These sets are pairwise disjoint, $A_i\subset D_i$ and
\[
 \Sigma^2=\left(\bigcup_i A_i\right)\cup\mathscr E_n .
\]
We have $\Phi_n=E_i$ on $A_i$ and $\Phi_n={\rm Id}$ on
$\mathscr{E}_n$.
We claim that $A_i$ is $E_i$-invariant.
Since $E_i$ is an involution on $D_i$, this also gives
$\Phi_n^2={\rm Id}$.
Once this is proved, Lemma \ref{lem:fixed} implies
that for every measurable $A$ it holds
$$
\PP(\Phi_n^{-1}A)
 =\PP(\mathscr E_n\cap A)+\sum_i\PP(A_i\cap E_i^{-1}A)
 =\PP(\mathscr E_n\cap A)+\sum_i\PP(A_i\cap A)=\PP(A).
$$

We now prove that $A_i$ is $E_i$-invariant.
This means that if the algorithm couples $(x,y)$ at position $i$, then
the same occurs for $E_i(x,y)=(x',y')$, and not before.
Let $j<i$ be a position visited by the marker for $(x,y)$.
Clearly $x'_j=x_j$ and $y'_j=y_j$. We have two cases:
\begin{enumerate}[$\circ$]
\item $x_j\neq y_j$: then $x'_j\neq y'_j$ and
the marker moves to $j+m$ in both cases.
\item $x_j=y_j$: since the coupling for $(x,y)$ failed at
position $j$, a minimally forbidden word with right endpoint
$r_j\leq i$ appears in $E_j(x,y)$. Since $E_j(x',y')$ and
$E_j(x,y)$ agree up to position $i$, the least such endpoint
is also $r_j$ for $(x',y')$.
\end{enumerate}
Thus the marker visits the same positions up to $i$, where
the coupling also succeeds for $(x',y')$ since $E_i(x',y')=(x,y)$.
This completes the proof.
\end{proof}

For convenience, in the sequel we omit the dependence of $\mathscr E_n$ on $m$, which will
be chosen sufficiently large and then kept fixed.

\begin{theorem}\label{prop:tail}
For all $m\geq m_0$ large enough, there are $C,c>0$,
depending on $m$, such that
\[
 \beta_\mu(n)\leq\PP(\mathscr E_n)\leq Ce^{-cn},\ \ \forall n\geq 1.
\]
\end{theorem}

\begin{proof}
Let $\Lambda=m\Z\cap[0,n)$ and $N=\#\Lambda=\lceil n/m\rceil$.
We say that $j\in\Lambda$ is good for $(x,y)$ if
$S^j(x,y)\in G_m$. Denote by $H_n$ the set of pairs having
at least $pN/2$ good positions. By Lemma~\ref{lem:frequency},
\[
 \PP(H_n^c)\leq C_m e^{-c_mN}.
\]
We discard this exponentially small set and fix $(x,y)\in\mathscr E_n\cap H_n$. We claim that every good
position $j$ belongs to an interval $I$ of length $>m$ such that $(x,y)\in B_I$.
This also includes good positions skipped by the marker.

To prove the claim, let $i$ be the last position visited by the marker
at or before $j$. If $i=j$, then $x_i=y_i$ since $j$ is good.
If $i<j$, we also have $x_i=y_i$, since otherwise the marker
would move to $i+m\leq j$. Since the coupling fails at $i$,
let $I=[a,r_i]$ be the interval of occurrence of a minimally
forbidden word in $[x,y]_i$ or $[y,x]_i$. Necessarily $a\leq i<r_i$.
By the choice of $i$, we have
$j<m\left\lceil\frac{r_i}{m}\right\rceil$
and so $j<r_i$ since $j\in m\Z$. Thus $j\in I$ and
$(x,y)\in B_I$. If $i=j$, then $|I|>m$ since $j$ is good.
If $i<j$, then $|I|>j-i\geq m$. This proves the claim.

Among these intervals choose a minimal cover $I_1,\ldots,I_k$
of the good positions, ordered by increasing left endpoints.
By minimality, the right endpoints are also strictly increasing.
Moreover, $I_s\cap I_{s+2}=\varnothing$, otherwise we could delete $I_{s+1}\subset I_s\cup I_{s+2}$. Hence the intervals with odd
indices are pairwise disjoint, and the same holds for those
with even indices. Since the positions in $\Lambda$ are spaced by $m$,
\[
 \frac{pN}{2}\leq\sum_{s=1}^k\#(I_s\cap\Lambda)
 \leq\sum_{s=1}^k\left(1+\frac{|I_s|}{m}\right)
 \leq\frac{2}{m}\sum_{s=1}^k |I_s|.
\]
It follows that one of the two families has total length at
least $\tfrac{pmN}{8}\geq \tfrac{pn}{8}$.

Let $\mathscr H$ be the collection of all finite intervals
in $\Z$ of length $>m$ intersecting $\Lambda$, and
let $\mathscr J^*$ be the collection of finite families $\mathcal J$
of pairwise disjoint
intervals in $\mathscr H$ with $L(\mathcal J):=\sum_{I\in\mathcal J}|I|\geq pn/8$.
By the preceding argument and Lemma~\ref{lem:disjoint},
$$
\PP(\mathscr E_n\cap H_n)
 \leq K_0\sum_{\mathcal J\in\mathscr J^*} e^{-\delta L(\mathcal J)}
 \leq K_0 e^{-\frac{\delta pn}{16}}
 \prod_{I\in\mathscr H}\left(1+e^{-\frac{\delta |I|}{2}}\right)
$$
since $e^{-\delta L(\mathcal J)}\leq
e^{-\frac{\delta pn}{16}}e^{-\frac{\delta L(\mathcal J)}{2}}$. 
Each position in $\Lambda$ belongs to exactly $\ell$ intervals
of length $\ell$ in $\Z$. Hence there are at most $N\ell$ such
intervals in $\mathscr H$. Since $N\leq n$,
\[
 \prod_{I\in\mathscr H}\left(1+e^{-\frac{\delta |I|}{2}}\right)
 \leq\exp\left(n\sum_{\ell>m}\ell e^{-\frac{\delta\ell}{2}}\right).
\]
Taking $m\geq m_0$ large enough so that the sum inside the exponential above is at most
$\delta p/32$, we obtain that
\[
 \PP(\mathscr E_n)
 \leq C_m e^{-c_m N}+K_0 e^{-\frac{\delta pn}{32}}
 \leq Ce^{-cn}.
\]

Finally, let $(x,y)$ have law $\PP$ and put
$(x',y')=\Phi_n(x,y)$. By Lemma~\ref{lem:involution},
$(x',y')$ also has law $\PP$. In particular $x'$ has law
$\mu$, while $x$ and $y$ are independent. Hence:
\begin{enumerate}[$\circ$]
\item[$\circ$] $(x'_{\leq0},x'_{\geq n})$ has the
joint law $\Law(X_{\leq0},X_{\geq n})$.
\item[$\circ$] $(x_{\leq0},y_{\geq n})$ has the product law
$\Law(X_{\leq0})\otimes\Law(X_{\geq n})$.
\end{enumerate}
On $\mathscr E_n^c$ the exchange
occurs at a position $0\leq i<n$, so these two pairs agree.
Writing $U,V$ for the two pairs, for every Borel set $B$ we have
\[
 |\PP(U\in B)-\PP(V\in B)|
 \leq\int|\ind_B(U)-\ind_B(V)|\dd\PP
 \leq\PP(U\ne V)\leq\PP(\mathscr E_n).
\]
Taking the supremum over $B$ gives $\beta_\mu(n)\leq\PP(\mathscr E_n)$.
\end{proof}

Fixing $m$ as in Theorem \ref{prop:tail} completes the proof
of Theorem~\ref{thm:symbolic}.

% ------------------------------------------------------------------
\section{Finite horizon dispersing billiards}\label{sec:language}

Let $B_1,\ldots,B_d$ be pairwise disjoint closed strictly convex
scatterers with $C^3$ boundaries of positive curvature in the flat
torus $\T^2$.
Write $\Omega=\T^2\setminus\bigcup_{i=1}^d B_i$. We consider the {\em billiard map} or
{\em collision map} on $M=\partial\Omega\times[-\pi/2,\pi/2]$
as the map $T:M\to M$ sending a pair $(r,\vf)\in M$ to
$(r',\vf')$ equal to the collision configuration defined from $(r,\vf)$.
We assume {\em finite horizon}: every infinite ray in $\T^2$
meets the interior of some scatterer. We do not assume sparse recurrence.

We call each connected component of $M$ a {\em collision annulus}.
As in \cite{CM}, let $\SSing_0=\partial\Omega\times\left\{-\tfrac{\pi}{2},\tfrac{\pi}{2}\right\}$ be the grazing
set. For $j,k\geq0$ write
\[
 \SSing_{\pm j}=\bigcup_{i=0}^jT^{\mp i}\SSing_0,\qquad
 M_{-k}^j=M\setminus(\SSing_{-k}\cup\SSing_j),\qquad
 M'=\bigcap_{j\geq1}M_{-j}^j.
\]
As in \cite{CD}, let $\mathcal P=\{Y_a:a\in A\}$ consist of the connected components
of $M_{-1}^1$, which is the open family of continuity domains of 
$T$ and $T^{-1}$.
Its boundary is
$\partial\mathcal P=\SSing_{-1}\cup\SSing_1$.
Each $z\in M'$ has a natural coding $c(z)\in A^\Z$ defined by
\[
 c(z)_i=a\ \Longleftrightarrow\ T^iz\in Y_a.
\]
Let $\Sigma=\cl{c(M')}$, which is a subshift of 
$A^\Z$.\footnote{\cite{CD} writes $\check X=\cl{c(M')}$.}
Let $h=\htop(\Sigma)$.

For a word $w=w_i\cdots w_j$, let
$$
[w]_{[i,j]}=\bigcap_{t=i}^j T^{-t}Y_{w_t}
$$
denote a cylinder in $M$.
For $z\in M'$, we have
$z\in[w]_{[i,j]}$ if and only if $c(z)_{[i,j]}=w$.
We omit the interval of definition when the context is clear.

By \cite{CD},
a word is admissible if and only if the corresponding
cylinder is nonempty. The next result summarizes the
results from \cite{CD} that we will need.

\begin{proposition}[\cite{CD}]\label{prop:CD}\leavevmode
\begin{enumerate}[{\rm (1)}]
 \item The map $c^{-1}:c(M')\to M'$ has a H\"older continuous extension
 $\pi:\Sigma\to M$. More precisely, there are $C_0,\lambda>0$ such
 that for all $x,y\in\Sigma$ and $k\geq0$,
 \begin{equation}\label{eq:diam}
  x_{[-k,k]}=y_{[-k,k]}\quad\Longrightarrow\quad
  d(\pi(x),\pi(y))\leq C_0e^{-\lambda k}.
 \end{equation}
 \item $h=\htop(T)>0$ and the language of $\Sigma$ satisfies
 the language bound \eqref{eq:counts}.
 \item $\Sigma$ has a unique MME $\mu$, and it is mixing of all orders.
 \item The unique MME of $T$ is $\mum=\pi_*\mu$ and
 $\pi\circ\sigma=T\circ\pi$ modulo $\mu$.
\end{enumerate}
\end{proposition}

In a collision annulus, consider a domain of the form
\begin{equation}\label{eq:lens}
 V=\{(r,\vf): r\in I,\ f_-(r)<\vf<f_+(r)\}
\end{equation}
where $I=[a,b]$ is a proper closed arc oriented by increasing $r$ and
$f_\pm$ are continuous functions on $I$ satisfying $f_-\leq f_+$
with equality exactly at the endpoints of $I$. We write $I=I_V$
when dealing with multiple domains.

\medskip
\noindent
{\sc Tips of a domain:} The \emph{tips} of $V$ are the two points
$(a,f_{\pm}(a))$ and $(b,f_{\pm}(b))$ .

The tips are the only points of $\cl V$ lying over
the endpoints of $I$.
We distinguish two special types of domain. 

\medskip
\noindent
{\sc Increasing/decreasing domain:} $V$ is \emph{increasing/decreasing} if
both $f_{\pm}$ are nondecreasing/nonincreasing.

\begin{proposition}\label{prop:cylinders}
The following are true.
\begin{enumerate}[{\rm (1)}]
 \item For $k,n\geq1$, the nonempty cylinders $[w]_{[1-k,n-1]}$,
 $w\in A^{k+n-1}$, are precisely the connected components of $M_{-k}^n$.
 \item For $k\geq1$, the cylinders $[w]_{[-k,-1]}$, $w\in\LL_k$,
 are distinct components of $M_{-(k+1)}^0$, and each is an increasing
 domain. Similarly for the cylinders $[w]_{[1,k]}$, which are
 distinct components of $M_0^{k+1}$, each a decreasing domain.
 \item {\sc Complexity bounds:} there is $K>0$ such that for every $q\in M$ and $k\geq1$,
 \begin{equation}\label{eq:incidence}
  \#\left\{w\in\LL_k:q\in\cl{[w]_{[-k,-1]}}\text{ or }q\in\cl{[w]_{[1,k]}}\right\}
  \leq Kk.
 \end{equation}
\end{enumerate}
\end{proposition}

\begin{proof}
For (1), see \cite[Lemmas~3.1 and~3.3]{BD}. Part (2) follows from part (1), \cite[Exercise~4.56]{CM} and time reversibility.
For the fact that the closures of the $r$-projections of these cylinders
are proper arcs, see \cite[proof of Proposition~3.13]{CD}.
Finally, part (3) follows from the linear complexity bound of Bunimovich,
Sinai and Chernov \cite[Lemma~8.4]{BSC}. For either sign,
$\SSing_{\pm(k+1)}$ cuts a small neighborhood of $q$ into at most
$C(k+1)$ sectors \cite[proof of Lemma~5.2]{Che}. By (2), the cylinders
counted for each sign are disjoint and each contains a sector.
Thus there are at most $2C(k+1)\leq 4Ck$ such words.
\end{proof}

\begin{remark*}
The intersection of an increasing domain $U'$ and a decreasing domain
$S'$ in a collision annulus may be disconnected. Indeed, $I_{U'}$ and
$I_{S'}$ are arcs of a circle and may intersect in two disjoint arcs.
\end{remark*}

The next result is the crucial geometrical property that gives the complexity gap of words. In some sense, it states that a minimally forbidden word is defined by a subword of half its size.

\begin{lemma}\label{lem:tips}
Let $U\subset U'$ be increasing domains and $S\subset S'$ decreasing
domains in the same collision annulus. Suppose that a connected
component $D$ of $U'\cap S'$ satisfies
\[
 D\cap U\ne\varnothing,\qquad D\cap S\ne\varnothing,\qquad
 D\cap U\cap S=\varnothing .
\]
Then either a tip of $U$ belongs to $\cl{S'}$ and/or a tip of $S$ belongs
to $\cl{U'}$.
\end{lemma}

What we have in mind is a minimally forbidden word $avcwb$, where
$a,b,c\in A$ and $v,w$ are nonempty words of nearly equal length.
Placing $c$ at position zero, we take
\[
 U=[av]\subset U'=[v],\qquad D=[vcw],\qquad S=[wb]\subset S'=[w].
\]
This will become explicit in the next proposition.

\begin{proof}[Proof of Lemma \ref{lem:tips}]
Suppose that the conclusion fails. The idea is that, since
no tip of $U$ belongs to $\cl{S'}$ and no tip of $S$ belongs
to $\cl{U'}$, both $U$ and $S$ must cross $D$ entirely, and hence
must intersect inside $D$ (see Figure~\ref{fig:tips}).
We formalize this argument by comparing their vertical sections
from left to right.

Write $u_\pm$ and $s_\pm$ for the boundary functions of $U'$
and $S'$, respectively. Since the base arcs lie on a circle, we
first specify the interval on which
we compare these functions. Let $J=[a,b]$ be the component of
$I_{U'}\cap I_{S'}$ containing the projection of $D$ onto the
$r$-coordinate. We claim that
\[
 D=\{(r,\vf)\in U'\cap S':r\in J\}.
\]

At $a$ and $b$ at least one of the two vertical sections is empty.
For $r\in(a,b)$ the sections intersect if and only if
$u_-(r)<s_+(r)$ and $s_-(r)<u_+(r)$. If the first inequality
holds at $r$, then by monotonicity
\[
 u_-(t)\leq u_-(r)<s_+(r)\leq s_+(t),\ \ \forall t\in (a,r).
\]
Similarly, if the second inequality holds at $r$, then
\[
 s_-(t)\leq s_-(r)<u_+(r)\leq u_+(t),\ \ \forall t\in (r,b).
\]
Thus, by continuity, the subsets of $(a,b)$ where these inequalities
hold are of the form $(a,c)$ and $(d,b)$, respectively. Since
$D\ne\varnothing$, we have $a\leq d<c\leq b$. Hence the vertical
sections of $U'\cap S'$ over $J$ are nonempty only for
$r\in(d,c)$, where they are open intervals with continuous endpoints.
Hence the part of $U'\cap S'$ over $J$ is connected and
therefore equals $D$.

Let $J_1=I_U\cap J$ and $J_2=I_S\cap J$, which are intervals because
the configuration is local. Both have nonempty interior
because $D$ meets both $U$ and $S$. Write $J_i=[a_i,b_i]$.
See Figure~\ref{fig:tips} below.

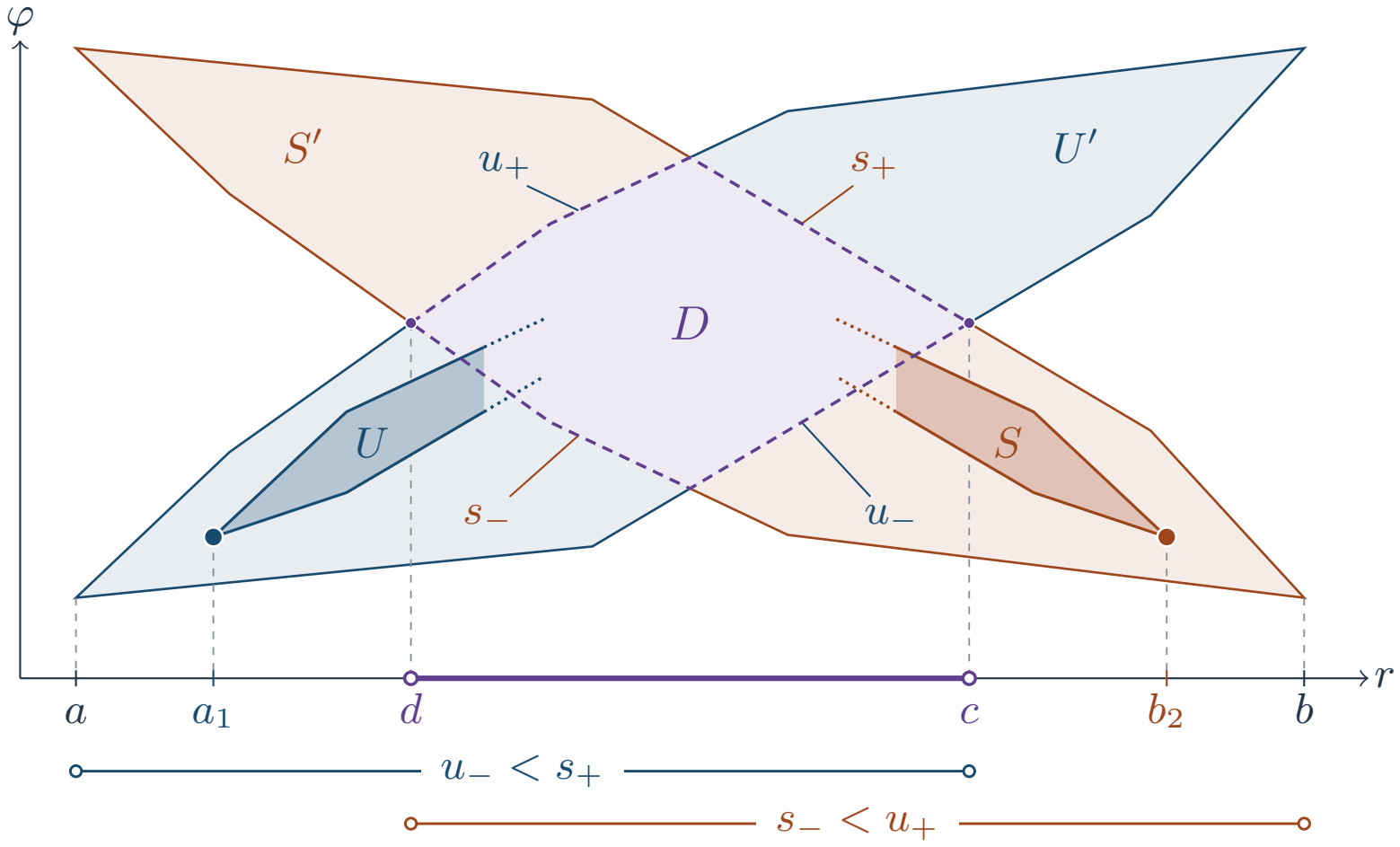
\begin{figure}[htbp]
\centering
\begingroup
\color{black}
\begin{tikzpicture}[x=1pt,y=.94pt,scale=.9,font=\small,
  every node/.style={inner sep=1pt,text=axisink},
  guide/.style={axisink!55,dash pattern=on 1.6pt off 1.7pt,line width=.35pt}]
  \begin{scope}[xscale=65,yscale=41]
    \drawdomains
  \end{scope}
  \foreach \side/\ink/\upperY/\lowerY in
    {1/unstable/27.88/-24.6,-1/stable/24.6/-27.88}{
    \begin{scope}[xscale=\side]
      \draw[guide] (-143,-68.06)--(-143,-88);
      \draw[guide] (-111,-53)--(-111,-88);
      \draw[guide] (-65,0)--(-65,-88);
      % Only the end next to the marked tip is shown.
      \fill[inner domain=\ink] (-111,-53)--(-80,-22)--(-48,-6)
        --(-48,-22)--(-80,-42)--cycle;
      \draw[inner edge=\ink] (-48,-6)--(-80,-22)--(-111,-53)
        --(-80,-42)--(-48,-22);
      \draw[\ink,densely dotted,line width=.65pt] (-48,-6)--(-34,1) (-48,-22)--(-34,-13.25);
      \filldraw[domain tip=\ink] (-111,-53) circle (2.2pt);
      \draw[\ink,line width=.4pt] (-26,\upperY)--(-38,34) (26,\lowerY)--(42,-43);
    \end{scope}
  }
  \begin{scope}[xscale=65,yscale=41]
    \draw[overlap edge] \boundaryD;
  \end{scope}
  \foreach \x in {-65,65}
    \filldraw[fill=overlap,draw=white,line width=.35pt] (\x,0) circle (1.35pt);
  \node[text=overlap,font=\normalsize] at (0,0) {$D$};
  \node[text=unstable] at (90,44) {$U'$};
  \node[text=stable] at (-90,44) {$S'$};
  \node[text=unstable] at (-74,-29.5) {$U$};
  \node[text=stable] at (74,-29.5) {$S$};
  \node[text=unstable] at (-43,39) {$u_+$};
  \node[text=stable] at (43,39) {$s_+$};
  \node[text=unstable] at (47,-48.5) {$u_-$};
  \node[text=stable] at (-47,-48.5) {$s_-$};
  \draw[axisink,->] (-156,-88)--(-156,70) node[above] {$\vf$};
  \draw[axisink,->] (-156,-88)--(158,-88) node[right] {$r$};
  \draw[overlap,line width=1.15pt] (-65,-88)--(65,-88);
  \foreach \x/\letter/\ink in {-143/a/axisink,-111/a_1/unstable,111/b_2/stable,143/b/axisink}{
    \draw[\ink] (\x,-86)--(\x,-90) node[below,text height=1.5ex,text=\ink] {$\letter$};
  }
  \foreach \x/\letter in {-65/d,65/c}{
    \draw[overlap,fill=white,line width=.65pt] (\x,-88) circle (1.45pt);
    \node[text=overlap,below,text height=1.5ex] at (\x,-90) {$\letter$};
  }
  \foreach \leftend/\rightend/\y/\ineq/\ink in
    {-143/65/-111/{u_-<s_+}/unstable,-65/143/-124/{s_-<u_+}/stable}{
    \draw[\ink,line width=.55pt] (\leftend,\y)--(\rightend,\y)
       node[midway,fill=white,inner xsep=4pt,text=\ink] {$\ineq$};
    \foreach \x in {\leftend,\rightend}
      \draw[\ink,fill=white,line width=.55pt] (\x,\y) circle (1.3pt);
  }
\end{tikzpicture}
\endgroup

\caption{Configuration of the domains $U,U',S,S',D$ above $J$.}
\label{fig:tips}
\end{figure}

If the left tip of $U$ lies over $J$, it lies strictly below $S'$.
Indeed, it is outside $\cl{S'}$ and, if it were above $S'$, then
by monotonicity $U$ would lie above $S'$ on all of $J_1$ and so 
could not intersect $D$. Similarly, if the right tip of
$U$ lies over $J$, it lies strictly above $S'$. 
For the tips of $S$ over $J$ the order is reversed: its left tip 
lies above $U'$ and the right tip below $U'$.

Let $r_0=\max\{a_1,a_2\}$ and $r_1=\min\{b_1,b_2\}$. We claim that
$r_0<r_1$. Since $a_i<b_i$, it is enough to show that $a_1<b_2$ and
$a_2<b_1$. The first inequality is clear if $a_1=a$ or $b_2=b$.
Otherwise, the left tip of $U$ lies over $a_1$ and the right tip of
$S$ over $b_2$. By the above and since $U\subset U'$ and $S\subset S'$,
\[
 u_-(a_1)<s_-(a_1)\qquad\text{and}\qquad u_-(b_2)>s_-(b_2).
\]
Since $u_- - s_-$ is nondecreasing, we get $a_1<b_2$. Similarly,
using $u_+ - s_+$, we get $a_2<b_1$.

Thus $J_1\cap J_2=[r_0,r_1]$ with $r_0<r_1$.
Each endpoint of $J_1\cap J_2$ is an endpoint of $I_U$ or $I_S$.
We have two cases:
\begin{enumerate}[$\circ$]
\item If $r_0$ is the left endpoint of $I_U$, the vertical section of
$\cl U$ at $r_0$ consists of the left tip of $U$, whose height is
strictly less than $s_-(r_0)$. 
\item If $r_0$ is the left endpoint of
$I_S$, the vertical section of $\cl S$ at $r_0$ consists of the
left tip of $S$, whose height is strictly greater than $u_+(r_0)$.
\end{enumerate}
Since $S\subset S'$ and $U\subset U'$, in either case the vertical
section of $\cl U$ at $r_0$ lies strictly below that of $\cl S$.
Similarly, at $r_1$ it lies strictly above that of $\cl S$.
The midpoints of the vertical sections of $\cl U$ and $\cl S$
vary continuously with $r$. Hence they coincide for some $r$ in the interior of
$J_1\cap J_2$, giving a point of $D\cap U\cap S$, a contradiction.
\end{proof}

\begin{proposition}\label{prop:gap}
For the billiard language there are $C,D>0$ such that
\begin{equation}\label{eq:gapintro}
 \#\FF_n\leq Cn e^{nh/2}\leq D e^{3nh/4},\ \ \forall n\geq 1.
\end{equation}
In particular, the complexity gap \eqref{eq:forbidden} holds with $\eta=h/4$.
\end{proposition}

\begin{proof}
Only the first inequality requires proof. We assume $n\geq 5$. Put $k=\lfloor(n-3)/2\rfloor$ and
$\ell=n-3-k$. Write a minimally forbidden word of length $n$ as
\[
 avcwb
\]
where $a,b,c\in A$, $|v|=k$ and $|w|=\ell$.
Place $c$ at time zero. In what follows, each subword keeps its
position in $avcwb$, as in Figure~\ref{fig:cylinders}. Thus
$[av]\subset[v]$ are past cylinders ending at $-1$, and
$[wb]\subset[w]$ are future cylinders starting at $1$.

Let $D=[vcw]=[v]\cap Y_c\cap[w]$. Since $avcwb$ is minimally forbidden,
we have
\[
\left\{
 \begin{aligned}
 [av]\cap D&=[avcw]\ne\varnothing,\\
 [wb]\cap D&=[vcwb]\ne\varnothing,\\
 [av]\cap D\cap[wb]&=[avcwb]=\varnothing.
 \end{aligned}\right.
\]
\begin{figure}[htbp]
\centering
\begingroup
\color{black}
% The letters above the two diagrams are placed at the same times in both.
\begin{tikzpicture}[x=1pt,y=1pt,font=\small,
  every node/.style={inner sep=0pt,text=axisink}]
  \foreach \leftx/\rightx/\where/\ink in
    {-130/-17/Past/unstable,-14/14/Present/axisink,17/130/Future/stable}{
    \node[text=\ink,font=\footnotesize] at ({(\leftx+\rightx)/2},48) {\where};
    \draw[\ink,line width=.45pt] (\leftx,41)--(\rightx,41);
  }
  \foreach \leftx/\rightx/\letter/\timeslot/\ink in
    {-130/-99/a/{-k-1}/unstable,-96/-17/v/{-k,\ldots,-1}/unstable,
     -14/14/c/0/axisink,17/96/w/{1,\ldots,\ell}/stable,99/130/b/{\ell+1}/stable}{
    \node[text=\ink,font=\normalsize] at ({(\leftx+\rightx)/2},33.5) {$\letter$};
    \draw[\ink,line width=.35pt] (\leftx,27)--(\rightx,27);
    \node[text=\ink,font=\footnotesize] at ({(\leftx+\rightx)/2},19.5) {$\timeslot$};
  }
  \foreach \panel/\offset in {1/-86,2/86}{
    \begin{scope}[shift={(\offset,-48)},x=49pt,y=49pt]
      \begin{scope}
        \clip (-1.64,-1.16) rectangle (1.64,1.16);
        \drawdomains
        % The past restriction ends at the tip q_{av}.
        \filldraw[inner edge=unstable,inner domain=unstable]
          (-2,-1.2)--(-.68,.384)--(-1.21,-.92)--(-2,-1.71)--cycle;
        \ifnum\panel=1
          \filldraw[inner edge=stable,inner domain=stable]
            (-2,2.15)--(0,-.05)--(2,-1.85)
            --(2,-1.39)--(0,.41)--(-2,2.61)--cycle;
        \else
          \filldraw[inner edge=stable,inner domain=stable]
            (2,-1)--(.68,.32)--(1.24,-.80)--(2,-1.56)--cycle;
        \fi
        \draw[overlap edge] \boundaryD;
      \end{scope}
      \draw[axisink!26,line width=.3pt] (-1.64,-1.16) rectangle (1.64,1.16);
      \node[text=stable] at (-1.38,.85) {$[w]$};
      \node[text=unstable] at (1.38,.85) {$[v]$};
      \node[text=unstable,font=\footnotesize] at (-1.39,-.775) {$[av]$};
      \draw[unstable] (-1.13,.085)--(-.68,.384);
      \filldraw[domain tip=unstable] (-.68,.384) circle[radius=2pt];
      \node[text=unstable] at (-1.32,.05) {$q_{av}$};
      \ifnum\panel=1
        \node[text=stable,font=\footnotesize] at (1.03,-.747) {$[wb]$};
        \node[text=overlap] at (-.10,-.43) {$[vcw]$};
        \node at (0,-1.39) {$q_{av}\in\overline{[w]}$};
      \else
        \node[text=stable,font=\footnotesize] at (1.39,-.67) {$[wb]$};
        \node[text=overlap] at (0,0) {$[vcw]$};
        \draw[stable] (1.13,.085)--(.68,.32);
        \filldraw[domain tip=stable] (.68,.32) circle[radius=2pt];
        \node[text=stable] at (1.32,.05) {$q_{wb}$};
        \node at (0,-1.39) {$q_{av}\in\overline{[w]},\quad q_{wb}\in\overline{[v]}$};
      \fi
    \end{scope}
  }
\end{tikzpicture}
\endgroup
\caption{Two possible configurations for a minimally forbidden word $avcwb$. On the left only $[wb]$ crosses
$[vcw]$. On the right neither $[av]$ nor $[wb]$ crosses it.}
\label{fig:cylinders}
\end{figure}
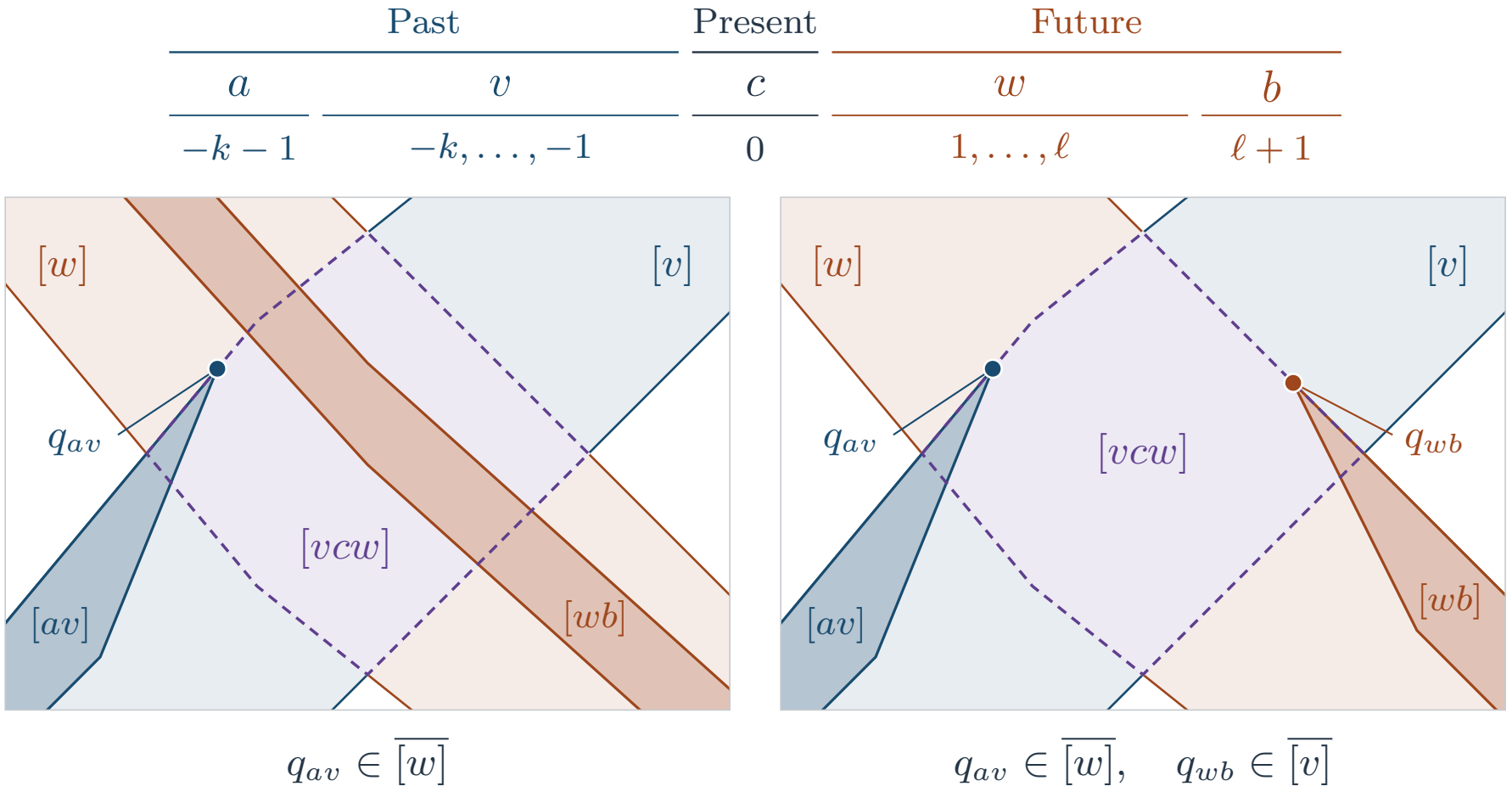
By Proposition~\ref{prop:cylinders}(2),
$D\subset[v]\cap[w]\subset M_{-(k+1)}^{\ell+1}$. By
Proposition~\ref{prop:cylinders}(1), $D$ is a
connected component of $M_{-(k+1)}^{\ell+1}$, hence also of $[v]\cap[w]$.

Now apply Lemma~\ref{lem:tips} with
$$
 U=[av],\quad U'=[v],\quad S=[wb],\quad S'=[w].
$$
Either a tip $q_{av}$ of $[av]$ belongs to $\cl{[w]}$ and/or a
tip $q_{wb}$ of $[wb]$ belongs to $\cl{[v]}$. In Figure~\ref{fig:cylinders},
$q_{av}\in\partial D$ in both drawings and both alternatives hold
in the one on the right.

In the first case, by \eqref{eq:counts} there are at most
$C_1e^{(k+1)h}$ choices for $av$ and two choices for $q_{av}$.
Once $q_{av}$ is fixed, \eqref{eq:incidence} gives at most
$K\ell$ choices for $w$. Only $c,b$ remain, giving at most
$(\#A)^2$ further choices. In the second case we choose
$wb,q_{wb},v,a,c$ in this order, obtaining the same bound with
$k$ and $\ell$ interchanged. Since $\max\{k+1,\ell+1\}\leq n/2$,
adding the two bounds gives $\#\FF_n\leq Cn e^{nh/2}$.
Increasing $C$ covers $n\leq4$.
Since $\sup_{n\geq1}n e^{-nh/4}<\infty$, the second inequality
in \eqref{eq:gapintro} follows.
\end{proof}

\begin{proof}[Proof of Theorem~\ref{thm:billiard}]
By Proposition~\ref{prop:CD}(2)-(3), $\mu$ is the unique MME of
$\Sigma$, it is totally ergodic, and the language satisfies
\eqref{eq:counts}. Proposition~\ref{prop:gap} gives
\eqref{eq:forbidden} with $\eta=h/4$. Theorem~\ref{thm:symbolic}
therefore gives $\beta_\mu(n)\leq Ce^{-cn}$.

Let $f,g\in C^\alpha(M)$ and put $F=f\circ\pi$, $G=g\circ\pi$.
By Proposition~\ref{prop:CD}(4) and the $\sigma$-invariance of $\mu$,
\[
 \Cov_{\mum}(f,g\circ T^n)=\Cov_\mu(F,G\circ\sigma^n).
\]

For $k\geq0$ and each $w\in\LL_{2k+1}$, choose a representative
$x^w\in\Sigma$ with $x^w_{[-k,k]}=w$. Define $F_k(x)=F(x^w)$
whenever $x_{[-k,k]}=w$.
Hence $\norm{F_k}_\infty\leq\norm{F}_\infty$, and by
\eqref{eq:diam} and the H\"older continuity of $f$, it holds
\[
 |F(x)-F_k(x)|
 =|f(\pi(x))-f(\pi(x^w))|
 \leq\norm{f}_{C^\alpha}d(\pi(x),\pi(x^w))^\alpha
 \leq C_0^\alpha e^{-\alpha\lambda k}\norm{f}_{C^\alpha}.
\]
Thus $\norm{F-F_k}_\infty\leq C_0^\alpha
e^{-\alpha\lambda k}\norm{f}_{C^\alpha}$, and similarly for $G$.

For $2k<n$, the functions $F_k$ and $G_k\circ\sigma^n$ depend on
coordinates $[-k,k]$ and $[n-k,n+k]$ respectively.
By invariance and the definition of total variation,
\[
 |\Cov_\mu(F_k,G_k\circ\sigma^n)|
 \leq 2\norm{f}_\infty\norm{g}_\infty\,\beta_\mu(n-2k).
\]
Using the bilinearity of the covariance with the above estimates
and Theorem \ref{thm:symbolic},
\[
 |\Cov_{\mum}(f,g\circ T^n)|
 \leq C_\alpha\big(e^{-\alpha\lambda k}+e^{-c(n-2k)}\big)
 \norm{f}_{C^\alpha}\norm{g}_{C^\alpha}.
\]
Taking $k=\lfloor n/3\rfloor$ completes the proof.
\end{proof}

\bibliographystyle{alpha}
\bibliography{biblio}

\end{document}